\documentclass[reqno]{amsart}
\usepackage[margin=1in]{geometry}
\usepackage{amssymb,stmaryrd}
\usepackage[hidelinks]{hyperref}

\newtheorem{MainTheorem}{Theorem}
\newtheorem{PriorLemma}{Lemma}[section]
\newtheorem{DensityLemma}[PriorLemma]{Lemma}
\newtheorem{Claim}[PriorLemma]{Lemma}
\newtheorem{Lemma4}[PriorLemma]{Lemma}
\newtheorem{Lemma5}[PriorLemma]{Lemma}

\theoremstyle{definition}
\newtheorem*{acknowledgement}{Acknowledgement}

\begin{document}

\title[Sumsets with prescribed asymptotic densities II]
  {Sumsets with prescribed lower and upper asymptotic densities II}

\author[G. Grekos]{Georges Grekos}
\author[R. K. Pandey]{Ram Krishna Pandey}
\author[S. T. Somu]{Sai Teja Somu}


\begin{abstract}
We show that for natural numbers $h, k,$ such that $k\geq 2$, and for real numbers $\alpha_1, \alpha_2$, such that $0< \alpha_1 \leq \alpha_2 < 1$, there exists a subset $A$ of $\mathbb{N} = \{0,1,2,\ldots\}$, such that for all finite subsets $B$ of $\mathbb{N}$ such that $\max B - \min B = h,$ the lower and upper asymptotic densities of $kA+B$ are $\alpha_1$ and $\alpha_2$, respectively.  
\end{abstract}

\maketitle

\section{Introduction}
Let \( \mathbb{N} \) denote the set of natural numbers \( \{0,1,2,\ldots\} \). For any subset \( A \subseteq \mathbb{N} \), we define
\[
\underline{d}(A) := \liminf_{n \to \infty} \frac{|A \cap \{0,1,\ldots,n\}|}{n}
\]
to be the lower asymptotic density of \( A \) and
\[
\overline{d}(A) := \limsup_{n \to \infty} \frac{|A \cap \{0,1,\ldots,n\}|}{n}
\]
to be the upper asymptotic density of \( A \). If \( \underline{d}(A) = \overline{d}(A) = \alpha \), then we put \( d(A) = \alpha \) and say that \( A \) has natural density \( \alpha \). For two sets \( A, B \subseteq \mathbb{N} \), we define the sumset
\[
A + B := \{a + b : a \in A, b \in B\}.
\]
For any \( k \) subsets \( A_1,\ldots,A_k \) of \( \mathbb{N} \), we define
\[
A_1 + \cdots + A_k := \{n_1 + \cdots + n_k : n_i \in A_i, \forall 1 \leq i \leq k\}.
\]
If \( A = A_1 = A_2 = \ldots = A_k \), then we put \( kA = A_1 + \cdots + A_k = \{n_1 + \cdots + n_k : n_i \in A, \forall 1 \leq i \leq k\} \). In \cite{Faisant}, it was proved that for any real number \( \alpha \in [0,1] \) and positive integer \( k \), there exists a subset of natural numbers \( A \) such that \( kA \) is of natural density \( \alpha \). In the same paper, seven questions were raised.

In \cite{Georges}, it was proved that for all real numbers $\alpha_1,\alpha_2$ such that $0\leq \alpha_1 \leq \alpha_2 \leq 1$, there exists a subset of natural numbers such that the lower and upper asymptotic density of $kA$ are $\alpha_1$ and $\alpha_2$, respectively. This solves the question Q5 in \cite{Faisant}.

In this paper, we address the following question that was asked in \cite{Faisant}.

Q6. Given a subset \( B \) of \( \mathbb{N} \), finite or of zero asymptotic
density, a real number \( \alpha \), \( 0 \leq \alpha \leq 1 \), and an integer \( k \geq 2 \), is there a set
\( A \subseteq \mathbb{N} \) such that \( d(B + kA) = \alpha \)? Search for ``thin'' and for ``thick'' such
sets \( A \).

In this paper, we deal with finite subsets $B$. We prove the following theorem.

\begin{MainTheorem}\label{MainTheorem}
For any two real numbers $0<\alpha_1\leq \alpha_2<1$ and natural numbers $h$ and $k$, with $k\geq 2$, there exists a set $A$ such that for all finite sets $B$ such that $\max B - \min B= h$ we have $\underline{d}(kA+B)=\alpha_1$ and $\overline{d}(kA+B)=\alpha_2$.  
\end{MainTheorem}

For the approach in \cite{Faisant},  the construction of $A$ such that $d(A+B)= \alpha$ depends heavily on the choice of the set $B$. Our present construction is much more general: $B$ can be any finite set satisfying very general conditions. Concretely, to construct $A$, we only need that
the quantity  $\max B  - \min B$  is fixed. It is the quantity $h$ in the theorem. Thus $B$  can be any subset of  $\{0,1,\ldots, h\}$ containing  $0$  and  $h$, or any translation of such a set.

\section{The proofs}
We need some lemmas to prove Theorem \ref{MainTheorem}. For any real numbers $a$, $b$ such that $a\leq b$, let $\llbracket a, b \rrbracket$ denote the set $[a,b] \cap \mathbb{Z}$. The proof of the following lemma is similar to the proof of \cite[Lemma 1]{Georges}.   
\begin{Lemma4}\label{Lemma4}
Let $p,q,h,k$ be natural numbers such that $k\geq 2$, $p\geq 1$, and $q\geq k(p-1)+h+1$. Let $\alpha,\beta$ be real numbers such that $\alpha>k\beta$ and $\beta>2$ and let $A_n = [\alpha^n,\beta\alpha^n]\cap (q.\mathbb{N}+\llbracket 0,p-1 \rrbracket)$ and $A=\bigcup_{n=1}^{\infty}A_n$. Then for any finite set of natural numbers $B$ such that $\max B - \min B = h$ we have \[\underline{d}(kA+B) = \frac{(k\beta-1)(k(p-1)+1+h)}{(\alpha-1)q}\]
and \[\overline{d}(kA+B) = \frac{\alpha(k\beta-1)(k(p-1)+1+h)}{k\beta(\alpha-1)q}.\]
\end{Lemma4}
\begin{proof}
Let $\min B = m$. Since $\underline{d}(kA+B) = \underline{d}(kA+(B-m))$ and $\overline{d}(kA+B) =  \overline{d}(kA+(B-m))$, without loss of generality we can assume $\min B = 0$ and $\max B = h$.
Let \[K_n = \bigcup_{n_1, \ldots, n_{k-1} \leq n}(A_n + A_{n_1}+\cdots+A_{n_{k-1}}).\] We have $kA = \bigcup_{n=0}^{\infty}K_n$.
As $\{0,h\} \subset B \subset \llbracket 0,h \rrbracket$, we have 
\[\bigcup_{n=0}^{\infty}(K_n+\{0,h\})\subset kA+B \subset \bigcup_{n=0}^{\infty}(K_n+\llbracket 0,h\rrbracket).\] 
As $A_n = [\alpha^n, \beta \alpha^n]\cap (q.\mathbb{N}+\llbracket 0,p-1 \rrbracket)$,  each element of $K_n+B = A_n+A_{n_1}+\cdots+A_{n_{k-1}}+B$ is greater than or equal to $\alpha^n$, for all sufficiently large $n$. Additionally, each element of $A_{n_i}$ is less than or equal to $\beta \alpha^n$ 
 and each element of $B$ is less than or equal to $h$, so we have that each element of $K_n+B$ is less than or equal to $k\beta \alpha^n+h$, for all sufficiently large $n$. This implies that \[K_n + B \subset [\alpha^n, k\beta \alpha^n+h].\] Each of the sets $A_n, A_{n_1}, \ldots,A_{n_{k-1}}$ is a subset of $q.\mathbb{N}+\llbracket 0,p-1\rrbracket$ and $B\subset \llbracket 0,h\rrbracket$ which implies $K_n + B\subset q.\mathbb{N}+\llbracket 0,k(p-1)+h \rrbracket$. Hence \begin{align}K_n + B \subset [\alpha^n, k\beta \alpha^n+h]\cap \left(q.\mathbb{N}+\llbracket0,k(p-1)+h \rrbracket\right).\end{align}
Now consider the least natural number $t$ such that there exists an $s\in \mathbb{N}$ such that $\llbracket sq,sq+p-1 \rrbracket\subset A_t.$ Now for any $n\geq t$ we have \begin{align*}
K_n+B &= \bigcup_{n_1,\ldots, n_{k-1}\leq n}\left(A_n+A_{n_1}+\cdots+A_{n_{k-1}}+B\right)\\
& \supset \bigcup_{i=1}^{k}\left(iA_n+(k-i)A_t+\{0,h\}\right)\\
& \supset \bigcup_{i=1}^{k}\left(iA_n+(k-i)\llbracket sq,sq+(p-1) \rrbracket+\{0,h\}\right).
\end{align*}
We have \begin{align*}&iA_n+(k-i)\llbracket sq,sq+(p-1) \rrbracket+\{0,h\}\\
= &iA_n + \llbracket(k-i)sq, (k-i)(sq+(p-1)) \rrbracket + \{0,h\}\\
= &i([\alpha^n, \beta \alpha^n] \cap (q.\mathbb{N}+\llbracket 0,p-1 \rrbracket))+\llbracket (k-i)sq, (k-i)(sq+(p-1)) \rrbracket + \{0,h\}.
\end{align*}
Observe that, except for $O(1)$ exceptions with respect to $n$, $iA_n+(k-i)\llbracket sq, sq+(p-1) \rrbracket$ contains all elements of $[i\alpha^n, i\beta \alpha^n]\cap (q.\mathbb{N}+\llbracket0,k(p-1) \rrbracket)$. Therefore, $iA_n + \llbracket(k-i)sq, (k-i)(sq+(p-1)) \rrbracket + \{0,h\}$, except for $O(1)$ exceptions, contains $[i\alpha^n, i\beta \alpha^n+h]\cap (q.\mathbb{N}+\llbracket 0,k(p-1)+h \rrbracket)$. 

Therefore, \[K_n+B\supset \bigcup_{i=1}^{k}\left([i\alpha^n, i\beta \alpha^n + h] \cap (q.\mathbb{N}+\llbracket0,k(p-1)+h \rrbracket)\setminus S_{n,i} \right)\]
for a set $S_{n,i}$ containing $O(1)$ elements. As $[\alpha^n, \beta \alpha^n + h] \cup [2\alpha^n, 2\beta \alpha^n+h] \cup \cdots \cup [k\alpha^n, k\beta \alpha^n+h] = [\alpha^n, k\beta \alpha^n+h]$ we have \begin{equation}K_n+B\supset [\alpha^n, k\beta \alpha^n+h] \cap (q.\mathbb{N}+\llbracket0,k(p-1)+h \rrbracket)\setminus \left(\bigcup_{i=1}^{k}S_{n,i}\right).\end{equation}
As \(\bigcup_{i=1}^{k} S_{n,i} \subset (q. \mathbb{N} + \llbracket 0,k(p-1)+h \rrbracket) \) contains \(O(1)\) elements and \(K_n + B\subset [\alpha^n, k \beta\alpha^n+h]\cap(q. \mathbb{N} + \llbracket 0,k(p-1) + h\rrbracket )\), we can conclude that there exists a positive integer \(M\), independent of \(n\), such that the cardinality of \(S_n = ([\alpha^n, k \beta\alpha^n+h]\cap(q \cdot \mathbb{N} + \llbracket 0,k(p-1)+h\rrbracket)) \setminus (K_n+B)\) is less than or equal to \(M\) for all \(n \in \mathbb{N}\).

We claim that \(S = \bigcup_{n=0}^{\infty} S_n\) is of zero density. Since for any positive integer \(N\), there are \(O(\log N)\) values of \(n\), such that \([\alpha^n, k \beta \alpha^n+h]\cap \llbracket 0,N\rrbracket\) is nonempty, there are \(O(\log N)\) values of \(n\), such that \(S_n \cap \llbracket 0,N\rrbracket\) is nonempty. Hence, \(\frac{|S \cap \llbracket 0,N\rrbracket|}{N} \leq \sum_{S_n \cap \llbracket 0,N\rrbracket \neq \emptyset} \frac{|S_n|}{N} \leq M \sum_{S_n \cap \llbracket 0,N \rrbracket \neq \emptyset} \frac{1}{N} = O(\frac{\log N}{N})\). From \(\frac{|S \cap \llbracket 0,N\rrbracket|}{N} = O(\frac{\log N}{N})\), we have \(d(S) = \lim_{N \to \infty} \frac{|S \cap \llbracket 0,N \rrbracket|}{N} = 0\).

Note that it is not hard to see that 

\begin{multline*}
\underline{d}\left(\bigcup_{n=0}^{\infty}[\alpha^n, k\beta \alpha^n+h]\cap \left(q.\mathbb{N}+\llbracket0,k(p-1)+h \rrbracket\right)\right)\\= \frac{(k\beta-1)(k(p-1)+1+h)}{(\alpha-1)q}
\end{multline*}


and \begin{multline*}\overline{d}\left(\bigcup_{n=0}^{\infty}[\alpha^n, k\beta \alpha^n+h]\cap \left(q.\mathbb{N}+\llbracket0,k(p-1)+h \rrbracket\right)\right)\\= \frac{\alpha(k\beta-1)(k(p-1)+1+h)}{k\beta(\alpha-1)q}.\end{multline*} These can be seen by
considering, for example, the subsequence $\alpha^l-1$, for sufficiently large $l$, for the lower asymptotic density and the subsequence $k\beta\alpha^l +h -(q - k(p-1)-h)$, with sufficiently large $l$, for the upper asymptotic density. By (1), (2) and the fact that $d(S) = 0$,
we obtain \[\underline{d}(kA+B) = \frac{(k\beta-1)(k(p-1)+1+h)}{(\alpha-1)q}\]
and \[\overline{d}(kA+B) = \frac{\alpha(k\beta-1)(k(p-1)+1+h)}{k\beta(\alpha-1)q}.\]
\end{proof}
\begin{PriorLemma}\label{PriorLemma}
Let $\theta>1$ be any irrational number and let $\delta \leq 1$ be any positive real number. Let $k$ and $b$ be non-negative integers such that $k\geq 2$ and $\{b\theta\}+k\delta\leq 1$.  Let $A=\{\lfloor n\theta\rfloor: n \in \mathbb{N}\setminus \{0\},\{n\theta\}\in (0,\delta) \}$. For every $\epsilon>0$, \[\left\{\lfloor n \theta \rfloor:\{n\theta\}\in \bigcup_{i=0}^{k-1}(\{b\theta\}+\epsilon+i\delta,\{b\theta\}-\epsilon+(i+1)\delta)\right\}\setminus (\lfloor b\theta \rfloor+kA)\] is a finite set. 
\end{PriorLemma}
\begin{proof}
It suffices to show that \[\{\lfloor n \theta \rfloor:\{n\theta\}\in (\{b\theta\}+\epsilon+j\delta,\{b\theta\}-\epsilon+(j+1)\delta)\}\setminus (\lfloor b\theta \rfloor+kA)\] is a finite set for all natural numbers $j$ satisfying $0\leq j \leq k-1$. Let $j$ be a natural number such that $0\leq j\leq k-1$. If $\epsilon\geq \frac{\delta}{2}$ then the lemma is trivially true (as $\{\lfloor n \theta \rfloor:\{n\theta\}\in \bigcup_{i=0}^{k-1}(\{b\theta\}+\epsilon+i\delta,\{b\theta\}-\epsilon+(i+1)\delta)\}= \{\}$). 

Let us assume $\epsilon < \frac{\delta}{2}$. Let $r$ be any positive integer such that $\frac{j\delta-\epsilon}{k-1}<\{r\theta\} <\min \{\frac{j\delta+\epsilon}{k-1}, \delta\}$. Notice that $\lfloor r\theta \rfloor \in A$.  We will show that \[\{\lfloor n \theta \rfloor:\{n\theta\}\in (\{b\theta\}+\epsilon+j\delta,\{b\theta\}-\epsilon+(j+1)\delta), n>(k-1)r+b\}\subset \lfloor b \theta\rfloor+kA\] which implies \[\{\lfloor n \theta \rfloor:\{n\theta\}\in (\{b\theta\}+\epsilon+j\delta,\{b\theta\}-\epsilon+(j+1)\delta)\}\setminus (\lfloor b\theta \rfloor+kA)\] is a finite set.

Let $n$ be any integer such that $n>(k-1)r+b$ and $\{n\theta\}\in (\{b\theta\}+\epsilon+j\delta,\{b\theta\}-\epsilon+(j+1)\delta)$.  We have 

\begin{align*}
\left\lfloor (n-(k-1)r-b)\theta \right\rfloor + (k-1)\left\lfloor r\theta \right\rfloor + \left\lfloor b\theta \right\rfloor - \left\lfloor n\theta \right\rfloor &= (n-(k-1)r-b)\theta \\&+ (k-1)r\theta + b\theta - n\theta 
 \\&- \left\{ (n-(k-1)r-b)\theta \right\} \\& - (k-1)\left\{ r\theta \right\}- \left\{ b\theta \right\}  + \left\{ n\theta \right\}
 \\&= - \left\{ (n-(k-1)r-b)\theta \right\} \\&- (k-1)\left\{ r\theta \right\} - \left\{ b\theta \right\} + \left\{ n\theta \right\}\\
&>- \left\{ (n-(k-1)r-b)\theta \right\} 
\\&-(j\delta+\epsilon)-\{b\theta\}+\{b\theta\}\\&+\epsilon+j\delta
\\&=- \left\{ (n-(k-1)r-b)\theta \right\}\\&>-1
\end{align*}
and \begin{align*}
\left\lfloor (n-(k-1)r-b)\theta \right\rfloor + (k-1)\left\lfloor r\theta \right\rfloor + \left\lfloor b\theta \right\rfloor - \left\lfloor n\theta \right\rfloor &= - \left\{ (n-(k-1)r-b)\theta \right\} \\&- (k-1)\left\{ r\theta \right\} - \left\{ b\theta \right\} + \left\{ n\theta \right\}\\
&\leq \{n\theta\}<1.
\end{align*}
Therefore, $\left\lfloor (n-(k-1)r-b)\theta \right\rfloor + (k-1)\left\lfloor r\theta \right\rfloor + \left\lfloor b\theta \right\rfloor - \left\lfloor n\theta \right\rfloor$ is an integer in $(-1,1)$. Hence
\[
\left\lfloor (n-(k-1)r-b)\theta \right\rfloor + (k-1)\left\lfloor r\theta \right\rfloor + \left\lfloor b\theta \right\rfloor - \left\lfloor n\theta \right\rfloor = 0
\]
and
\begin{align*}
\left\{ (n-(k-1)r-b)\theta \right\} &= \{n\theta\} -\{b\theta\} - (k-1)\{r\theta\}\\
&<\{b\theta\}-\epsilon +(j+1)\delta -\{b\theta\}-(k-1)\frac{j\delta+\epsilon}{k-1}\\&=\delta-2\epsilon<\delta.
\end{align*} It follows that $\lfloor (n-(k-1)r-b)\theta\rfloor \in A$ and $(k-1)\lfloor r\theta \rfloor + \lfloor (n-(k-1)r-b)\theta\rfloor +\lfloor b\theta \rfloor = \lfloor n\theta \rfloor \in kA+\lfloor b\theta \rfloor.$ Thus \[\{\lfloor n \theta \rfloor:\{n\theta\}\in (\{b\theta\}+\epsilon+j\delta,\{b\theta\}-\epsilon+(j+1)\delta), n>(k-1)r+b\}\subset \lfloor b \theta\rfloor+kA\] which implies \[\{\lfloor n \theta \rfloor:\{n\theta\}\in (\{b\theta\}+\epsilon+j\delta,\{b\theta\}-\epsilon+(j+1)\delta)\}\setminus (\lfloor b\theta \rfloor+kA)\] is a finite set.
\end{proof}
\begin{DensityLemma}\label{DensityLemma}
Let $\theta$ be any irrational number greater than $1$. Let $I\subset [0,1]$ be any finite union of open intervals. The density of $\{\lfloor n\theta \rfloor: \{n\theta\}\in I\}=\frac{\mu(I)}{\theta}$ where $\mu(I)$ is the Lebesgue measure of $I$.
\end{DensityLemma}
\begin{proof}
The uniform distribution of the sequence $(\{n\theta\})_{n\in \mathbb{N}}$ when $\theta$ is irrational (\cite{Kuipers}, p. 8; \cite{Strauch}, p. 2 - 72) implies 
\[d(\{n\in \mathbb{N}: \{n\theta\}\in I\}) = \mu(I)\] and so \[d(\{\lfloor n\theta \rfloor: \{n\theta\}\in I\})=\frac{\mu(I)}{\theta}.\]
\end{proof}
\begin{Claim}\label{Claim}
Let $\theta>1$ be any irrational number and let $k$ be any positive integer. Let $b_1,\ldots,b_r$ be natural numbers and  $\delta$ be any positive number. Let $B$ be the finite set given by 
$B=\{\lfloor b_1\theta \rfloor,\ldots, \lfloor b_r\theta \rfloor\}$. Let $m_1=\min\{\{b_i\theta\}:1\leq i\leq r\}$, $m_2=\max\{\{b_i\theta\}:1\leq i \leq r\}$ and let $A=\{\lfloor n\theta\rfloor: n \in \mathbb{N}\setminus \{0\},\{n\theta\}\in (0,\delta) \}$.  If $m_2+k\delta\leq 1$ and $m_1+k\delta\geq m_2$ then the density of $kA+B$ is equal to $\frac{m_2-m_1+k\delta}{\theta}$.
\end{Claim}
\begin{proof}
First we will prove that $kA+B$ is subset of $S=\{\lfloor n\theta \rfloor: \{n\theta\}\in (m_1,m_2+k\delta), n \in \mathbb{N} \setminus \{0\}  \}$. For any element $\lfloor n_1\theta \rfloor+\cdots+\lfloor n_k\theta \rfloor+\lfloor b_i\theta \rfloor$ of $kA+B$, we have $(n_1+\cdots+n_k+b_i)\theta\geq \lfloor n_1\theta \rfloor+\cdots+\lfloor n_k\theta \rfloor+\lfloor b_i\theta \rfloor$ and \begin{align*}(n_1+\cdots+n_k+b_i)\theta =& \lfloor n_1\theta \rfloor+\cdots+\lfloor n_k\theta \rfloor+\lfloor b_i\theta \rfloor \\&+\{n_1\theta\}+\cdots+\{n_i\theta\}+\{b_i\theta\}\\
< & \lfloor n_1\theta \rfloor+\cdots+\lfloor n_k\theta \rfloor+\lfloor b_i\theta \rfloor+k\delta+m_2
\\\leq & \lfloor n_1\theta \rfloor+\cdots+\lfloor n_k\theta \rfloor+\lfloor b_i\theta \rfloor+1.
\end{align*}
Hence $\lfloor(n_1+\cdots+n_k+b_i)\theta\rfloor=\lfloor n_1\theta \rfloor+\cdots+\lfloor n_k\theta \rfloor+\lfloor b_i\theta \rfloor$ and $\{(n_1+\cdots+n_k+b_i)\theta\}=\{n_1\theta\}+\cdots+\{n_i\theta\}+\{b_i\theta\}\in (m_1,m_2+k\delta)$ and therefore $kA+B\subset\{\lfloor n\theta \rfloor: \{n\theta\}\in (m_1,m_2+k\delta)\}=S$. Hence, by Lemma \ref{DensityLemma}, \begin{equation}\bar{d}(kA+B)\leq \bar{d}(S)=\frac{m_2-m_1+k\delta}{\theta}.\end{equation}
 Without loss of generality, assume $\{b_1\theta\}=m_1$ and $\{b_r\theta\}=m_2$.
 From Lemma \ref{PriorLemma}, it follows that for all $\epsilon>0$, $kA+B$ contains all, except for finitely many exceptions of the set $\{\lfloor n \theta \rfloor:\{n\theta\}\in \bigcup_{i=0}^{k-1}(\{b_1\theta\}+\epsilon+i\delta,\{b_1\theta\}-\epsilon+(i+1)\delta) \cup \bigcup_{i=0}^{k-1}(\{b_r\theta\}+\epsilon+i\delta,\{b_r\theta\}-\epsilon+(i+1)\delta), n \in \mathbb{N} \setminus \{0\}\}$. 
 
 We have $S = \{\lfloor n \theta \rfloor: \{n\theta\}\in (\{b_1\theta\}, \{b_r\theta\}+k\delta)\}$.  Let \[T_1 = \left\{\lfloor n \theta \rfloor: \{n\theta\}\in \bigcup_{i=0}^{k-1} [\{b_1\theta\}+i\delta, \{b_1\theta\}+i\delta+\epsilon]\right\},\] \[T_2 = \left\{\lfloor n \theta \rfloor: \{n\theta\}\in \bigcup_{i=0}^{k-1} [\{b_r\theta\}+i\delta, \{b_r\theta\}+i\delta+\epsilon]\right\},\] \[T_3 = \left\{\lfloor n \theta \rfloor: \{n\theta\}\in \bigcup_{i=0}^{k-1} [\{b_1\theta\}+(i+1)\delta - \epsilon, \{b_1\theta\}+(i+1)\delta]\right\},\] and \[T_4 = \left\{\lfloor n \theta \rfloor: \{n\theta\}\in \bigcup_{i=0}^{k-1} [\{b_r\theta\}+(i+1)\delta - \epsilon, \{b_r\theta\}+(i+1)\delta]\right\}.\] Except for finitely many exceptions, $kA+B$ contains $S\setminus \bigcup_{i=1}^{4}T_i$. Since $\underline{d}(S) = \frac{m_2-m_1+k\delta}{\theta}$ and for all $1\leq i \leq 4$ we have $\overline{d}(T_i)\leq k\epsilon$. Hence \begin{equation}
     \underline{d}(kA+B)\geq \frac{m_2-m_1+k\delta}{\theta} - 4k\epsilon,
 \end{equation}
 for all $\epsilon>0$. From (3) and (4), we have $d(kA+B) = \frac{m_2-m_1+k\delta}{\theta}.$
\end{proof}

\begin{Lemma5}\label{Lemma5}
Let $\alpha$ be any real number between $0$ and $1$ and let $h,k$ be any positive integers. There exists a $\delta>0$, with $\delta<\frac{\alpha}{k}$, $\delta>\frac{h\alpha}{2hk-\alpha k}$ and $\delta > \frac{h\alpha - h + \alpha}{\alpha k}$, such that $\frac{\alpha - k \delta}{h-\alpha}$ is irrational number.
\end{Lemma5}
\begin{proof}
As $h<2h-\alpha$ we have $\frac{h}{2h-\alpha}<1$ and $\frac{h\alpha}{2hk-\alpha k}<\frac{\alpha}{k}$. As $0<(\alpha-1)^2$, we have $(\alpha - 1) + \alpha<\alpha^2$ and since $(\alpha-1)<0$ we have $h(\alpha-1)+\alpha\leq (\alpha - 1) + \alpha <\alpha^2$. Dividing this inequality by $\alpha k$ on both sides we get $\frac{h\alpha - h + \alpha}{\alpha k}<\frac{\alpha}{k}$. Let $m = \max\{ \frac{h\alpha}{2hk-\alpha k}, \frac{h\alpha - h + \alpha}{\alpha k}\}$. From $0<\frac{h\alpha}{2hk-\alpha k}<\frac{\alpha}{k}$ and $\frac{h\alpha - h + \alpha}{\alpha k}<\frac{\alpha}{k}$ we have $0<m<\frac{\alpha}{k}$.

 Let $\beta$ be any positive irrational number less than $\frac{\alpha - km}{h-\alpha}$.  We can get a $\delta$ that satisfies all the conditions by solving the equation $\frac{\alpha - k\delta}{h-\alpha}=\beta$ for $\delta$. This is true since $0<\frac{\alpha - k\delta}{h-\alpha}=\beta<\frac{\alpha - km}{h-\alpha}$ implies $m<\delta<\frac{\alpha}{k}$.
\end{proof}

\begin{proof}[Proof of Theorem \ref{MainTheorem}]
Without loss of generality assume $0 = \min B$ and $h = \max B$. Let us divide the proof into several cases.

When $\alpha_1 = \alpha_2 = \alpha < 1$. For a $\delta>0$, with $\delta<\frac{\alpha}{k}$, $\delta> \frac{h\alpha}{2hk-\alpha k}$ and $\delta> \frac{h\alpha-h+\alpha}{\alpha k}$,  such that $\frac{\alpha-k\delta}{h-\alpha}$ is irrational (there exists such a $\delta$ from Lemma \ref{Lemma5}), let $\theta = 1+\frac{\alpha-k\delta}{h-\alpha}$. We have $B\subset \{0,\ldots, h\}$ and for all $b\in B$ we have $\lfloor b \theta \rfloor = b + \lfloor \frac{b\alpha-bk\delta}{h-\alpha} \rfloor = b$ since $0\leq \frac{b\alpha-bk\delta}{h-\alpha} \leq \frac{h\alpha-hk\delta}{h-\alpha}<1$. Hence $B = \{\lfloor b \theta \rfloor: b \in B\}$. We have $m_1 = \min\{\{b\theta\}: b \in B\} = 0$ and $m_2 = \max\{\{b\theta\}: b \in B\} = \max\{b\theta - \lfloor b\theta \rfloor: b \in B\} = \max\{b\theta - b: b \in B\} = h(\theta - 1)$. We have $\delta> \frac{h\alpha-h+\alpha}{\alpha k}$ implies $m_2+k\delta =h\frac{(\alpha-k\delta)}{(h-\alpha)}+k\delta = \frac{h\alpha-\alpha k\delta}{h-\alpha}<\frac{h\alpha - (h\alpha-h+\alpha)}{(h-\alpha)} = 1$ and  $\delta>\frac{h\alpha}{2hk-\alpha k} $ implies $m_1+k\delta-m_2 = k\delta - h\frac{(\alpha-k\delta)}{(h-\alpha)} = \frac{2hk\delta-\alpha k\delta - h\alpha}{h-\alpha}>0$. Hence $m_2+k\delta \leq 1$ and $m_1 + k \delta \geq m_2$. From Lemma \ref{Claim}, the density of $kA+B$ is equal to $\frac{m_2-m_1+k\delta}{\theta} = \frac{h\left(\frac{\alpha - k\delta}{h-\alpha}\right)+k\delta}{1 + \frac{\alpha - k\delta}{h-\alpha}}  = \alpha$.

When $0<\alpha_1<\alpha_2<1$. Choose positive integers $p$ and $q$ such that $q=k(p-1)+1+h$ if $2k\alpha_2-\alpha_1>2k-1$ and $\frac{(2k-1)(k(p-1)+1+h)}{(2k\alpha_2-\alpha_1)}<q<\frac{k(p-1)+1+h}{\alpha_2}$ if $2k\alpha_2-\alpha_1\leq 2k-1$. Let $\gamma = \frac{q}{k(p-1)+1+h}$. Setting $\alpha= \frac{(1-\gamma \alpha_1)\alpha_2}{(1-\gamma \alpha_2)\alpha_1}$ and $\beta = \frac{1-\gamma \alpha_1}{k(1-\gamma \alpha_2)}$, we have $\alpha>k\beta$. We claim that $\beta>2$. Observe that, if  $2k\alpha_2-\alpha_1>2k-1$, then $\frac{2k-1}{2k\alpha_2-\alpha_1}<\gamma = \frac{q}{k(p-1)+1+h}=1<\frac{1}{\alpha_2}$. If $2k\alpha_2-\alpha_1 \leq 2k-1$, then from the choice of $p$ and $q$, we have $\frac{2k-1}{2k\alpha_2-\alpha_1}<\gamma = \frac{q}{k(p-1)+1+h}<\frac{1}{\alpha_2}$. Therefore, in both cases, we have $\frac{2k-1}{2k\alpha_2-\alpha_1}<\gamma<\frac{1}{\alpha_2}$. As $k(1-\gamma\alpha_2)(\beta-2)= -(2k-1)+\gamma(2k\alpha_2- \alpha_1)$, which is greater than $0$ from the inequality $\gamma>\frac{2k-1}{2k\alpha_2-\alpha_1}$. Therefore, $k(1-\gamma \alpha_2)(\beta -2)>0$,  and as $k(1-\gamma \alpha_2)>0$, we have $\beta>2$. Let $A= \bigcup_{n=1}^{\infty}A_n$ where $A_n =[\alpha^n,\beta\alpha^n]\cap (q.\mathbb{N}+\llbracket0,p-1 \rrbracket)$. Then from Lemma \ref{Lemma4}, we have 
\[\underline{d}(kA+B) = \frac{(k\beta-1)(k(p-1)+1+h)}{(\alpha-1)q} = \frac{k\beta-1}{(\alpha-1)\gamma} =\alpha_1\]
and \[\overline{d}(kA+B) = \frac{\alpha(k\beta-1)(k(p-1)+1+h)}{k\beta(\alpha-1)q}= \frac{\alpha(k\beta-1)}{k\beta(\alpha-1)\gamma} = \alpha_2.\]
\end{proof}

\begin{acknowledgement}
The authors thank the referee for carefully reading the paper and offering suggestions to improve the manuscript.
\end{acknowledgement}

\end{document}